\documentclass[letterpaper]{amsart}
\usepackage{amsmath}
\usepackage{amstext}
\usepackage{amssymb}
\usepackage{amsfonts}
\usepackage{enumerate}
\usepackage{braket}
\usepackage{color}
\usepackage[all]{xy}
\usepackage{url}
\usepackage{bbm}
\usepackage{mathtools}
 \usepackage[new]{old-arrows}
 
\usepackage{hyperref,cleveref,graphics,mathrsfs}

\numberwithin{equation}{section}

\newtheorem{theorem}{Theorem}[section]
\newtheorem{lemma}[theorem]{Lemma}
\newtheorem{proposition}[theorem]{Proposition}
\newtheorem{corollary}[theorem]{Corollary}

\theoremstyle{definition}
\newtheorem*{acknowledgments}{Acknowledgments}
\newtheorem*{leanformalization}{Lean formalization}
 
 \newtheorem*{AIusage}{AI usage statement}
\newtheorem*{leanformalization*}{Lean formalization}

\newtheorem{remark}[theorem]{Remark}

\newcommand{\N}{{\mathbb{N}}}
\newcommand{\R}{{\mathbb{R}}}

\newcommand{\Q}{{\mathbb{Q}}}

\newcommand{\WF}{\mathrm{WF}}
\newcommand{\IF}{\mathrm{IF}}
\newcommand{\Tr}{\mathrm{Tr}}
\newcommand{\SB}{\mathrm{SB}}
\newcommand{\AP}{\mathrm{AP}}

\newcommand{\eps}{\varepsilon}

\title[Complexity of  complementably containing a given  subspace  ]{On the complexity of complementably  containing a given  subspace}

\author[K.\ Beanland]{Kevin Beanland}
\address[K. Beanland]{Department of Mathematics, Washington \& Lee University, 204 W. Washington St. Lexington, VA, 24450}
\email{beanlandk@wlu.edu}
\urladdr{kbeanland.wordpress.com}

\author[B.\ M.\ Braga]{Bruno M.\ Braga}

\address[B.\ M.\ Braga]{IMPA, Estrada Dona Castorina 110, 22460-320, Rio de Janeiro, Brazil}
\email{demendoncabraga@gmail.com}
\urladdr{https://sites.google.com/site/demendoncabraga/}
\thanks  {B. M. Braga  was partially supported by FAPERJ, grant E-26/204.317/2025,  by CNPq, grant 303182/2026-1, and by Serrapilheira, grant R-2501-51476.}

\begin{document}
\maketitle

\begin{abstract}
We show that if $E$ is an infinite dimensional  separable Banach space, then the class of all separable Banach spaces which contain $E$ isomorphically as a complemented subspace is complete analytic. This was known before only for infinite dimensional Banach spaces with the bounded approximation property. As a corollary, we obtain an alternative proof of a recent result of R.\ Smith which says that the class of separable Banach spaces with the approximation property is complete coanalytic. 

The novelty of our methods is the following: if  $\mathcal C$ is the collection of all isomorphically invariant  Banach space properties which are satisfied by the zero vector space and the reals and are stable under $\ell_1$-sums, and  $E$ is a separable Banach space, we construct a Borel function on the space of trees of natural numbers which takes well-founded trees to separable  Banach spaces satisfying all properties in $\mathcal C$ and the ill-founded trees to separable Banach spaces containing a complemented copy of $E$. 
\end{abstract}

\section{Introduction}

 This paper concerns descriptive set theoretical properties of separable Banach spaces. All Banach spaces are over the reals. Applications of such methods in Banach spaces can be traced back to the seminal work of Bourgain in which he showed that if a separable Banach space contains isomorphic copies of all separable reflexive spaces, then it must contain isomorphic copies of all separable Banach spaces (see \cite[Theorem 10]{Bourgain1980PAMS}). This was later formalized by Bossard in his PhD thesis (\cite{BossardThesis}), published in \cite{Bossard2002Fund}. Ever since, descriptive set theoretical methods in Banach space theory have become a standard tool in the area. We refer to the handbook survey \cite{ArgyrosGodefroyRosenthal2003Hndbook} and to the monograph 
 \cite{Dodos2010LectureNotes} for more details. 

Before stating our results, we briefly recall some of the basic terminology in the area. A \emph{standard Borel space} is a set $X$ together with a $\sigma$-algebra $\mathcal  A$ of subsets of $X$ for which there is a Polish topology $\tau$ on $X$ having $\mathcal A$ as its Borel $\sigma$-algebra, where a \emph{Polish topology} is one which is separable and complete with respect to some metric which generates it (we refer the reader to \cite{KechrisBook1995} for a detailed treatment of standard Borel spaces and descriptive set theory). Given a standard Borel space $(X,\mathcal A)$, the elements of $\mathcal A$ are called the \emph{Borel subsets} of $X$. The Borel subsets of a standard Borel space form the ground level of its \emph{projective hierarchy} and, at the first level, we have the \emph{analytic} and \emph{coanalytic} sets: a subset of $X$ is called \emph{analytic} if it is the image under a Borel map of a Borel subset of another standard Borel space; a subset of $X$ is called \emph{coanalytic} if its complement is analytic. In these notes, we will not go higher in the projective hierarchy than this.

Since there exist sets which are analytic but not coanalytic, one way of showing that a subset $A\subseteq X$ is not coanalytic (and, in particular, not Borel), is to show that every analytic subset is the preimage under a Borel map of $A$. Analytic sets  with this property are called \emph{complete analytic}. On the other hand, if $A$ is coanalytic and every coanalytic subset is the preimage under a Borel map of $A$, then $A$ is \emph{complete coanalytic}. In layman's terms, complete analytic and complete coanalytic sets should be seen as the most complex sets within analytic and coanalytic sets, respectively.

As separable Banach spaces form a proper class, in order to study descriptive properties of separable Banach spaces, we   first code this class as a standard Borel space.   By the famous Banach--Mazur theorem, every separable Banach space is linearly isometric to a subspace of the space of continuous functions endowed with the supremum norm, which we denote by $C[0,1]$. We let 
\[\SB=\{X\subseteq C[0,1]\mid X\text{ is a closed subspace}\}\]
and endow $\SB$ with the $\sigma$-algebra generated by 
\[\{X\in \SB\mid X\cap U\neq \emptyset\},\]
where $U$ ranges over all open subsets of $C[0,1]$. This is known as the  
\emph{Effros-Borel $\sigma$-algebra} and it makes $\SB$ into a standard Borel space. This coding of separable Banach spaces allows us to compute the complexity of classes of separable Banach spaces. Although this is only \emph{a} coding for the class of separable Banach spaces, it was shown by  Bossard that any ``reasonably defined'' coding gives rise to the same projective hierarchy  (see \cite[Proposition 2.8]{Bossard2002Fund}).

   One of the  results in Bossard's seminal work shows that for any given infinite dimensional separable Banach space $E$, the class of all separable Banach spaces which contain $E$ isomorphically is complete analytic (see  \cite[Corollary 3.3]{Bossard2002Fund}). Moreover, while not explicitly stated in his work, it is immediate from its proof that  if $E$ is infinite dimensional and has a Schauder basis, then the coding in $\SB$ of the separable Banach spaces which contain complementably a copy of $E$, i.e., 
\[\mathrm{CC}_E=\left\{X\in \SB\mid E\overset{c}\longhookrightarrow X\right\}\]
 is complete analytic; here the expression $E\overset{c}\longhookrightarrow X$ means that   $E$ is \emph{isomorphic to a complemented subspace of $X$}. Indeed, the fact that this class is analytic is straightforward (see Proposition \ref{Prop.Containing.Complemented.is.Analytic}); so the difficulty lies in showing it is complete analytic. For this part, Bossard's argument shows that,  considering   the standard Borel space of the trees of natural numbers $\mathrm{Tr}$ and  $p\in [1,\infty)$, there is a  Borel map $\varphi\colon \Tr\to \SB$  such that each $\varphi(T)$ is the $\ell_p$-tree sum of $E$ with respect to a fixed  Schauder basis of $E$ and the tree $T$  (we review trees in Section \ref{SectionCompleteCoanalytic}). Letting $\WF$ and $\IF$ denote the spaces of  \emph{well-founded} and \emph{ill-founded trees} in $\Tr$, respectively, and choosing $p$ appropriately, one can show that     $\varphi(T)$ does not contain $E$ for all $T\in \WF$ while  it contains $E$ complementably if $T\in \IF$. As $\IF$ is complete analytic (\cite[Theorem 27.1]{KechrisBook1995}), so is $\mathrm{CC}_E$.

 This result can easily be pushed to the class of  Banach spaces with the \emph{bounded approximation property}. Recall, a Banach space $E$ has the \emph{approximation property} (abbreviated as \emph{AP}) if   for all $\eps>0$ and all compact $K\subseteq E$ there is a finite rank bounded operator $T\colon E\to E$    such that $\|x-T(x)\|\leq \eps$ for all $x\in K$; if moreover the operator $T$ can be assumed to have norm at most $\lambda$ for some $\lambda\geq 1$ independent of $\eps$ and $K$, then $E$ has the \emph{bounded approximation property} (abbreviated as \emph{BAP}). While having a Schauder basis implies BAP, there are separable Banach spaces with BAP which do not have a Schauder basis (see \cite[Theorem 1.1]{Szarek1987Acta}). However, the same approach as in the previous paragraph can be used to show that $\mathrm{CC}_E$ is complete analytic for all infinite dimensional $E$ with BAP. Indeed, this follows since  a separable  Banach space   with BAP must be complemented in a Banach space with a Schauder basis (see \cite[Remark 4.13]{JohnsonRosenthalZippin1971Israel} or \cite[Theorem 1]{Pelczynski1971Studia}); so the same construction as above can be used for a space with BAP by replacing it with   this larger space with a Schauder basis in which the BAP space is complemented. Outside the realm of the bounded approximation property, it was not known whether $\mathrm{CC}_E$ can be Borel. We stress here that Bossard's technique does not apply in this setting since it is based on summing a given Schauder basis over trees and, for ill-founded trees, it produces a Banach space with this Schauder basis sitting there complementably. \\

We now describe our main findings.  The next theorem introduces a novel Borel reduction. Its main novelty lies in the non-necessity of a Schauder basis for the Banach  space $E$.

\begin{theorem}\label{Theorem.Map.Phi}
Let $\mathcal C$ be the collection of all isomorphically invariant Banach space properties which are stable under $\ell_1$-sums and satisfied by the zero vector space and the reals. For a given separable Banach space $E$, there is a Borel map $\Phi\colon \Tr\to \SB$ such that 
\begin{enumerate}
    \item $\Phi(T)$ has all properties in $\mathcal C$ for all $T\in \WF$, and 
    \item\label{Theorem.Map.Phi.Item2} $E$ is isometric to a $1$-complemented subspace of $\Phi(T)$  for all $T\in \IF$. 
\end{enumerate}
\end{theorem}

The collection $\mathcal C$ contains many interesting properties, including the approximation property, the Schur property, and the Radon--Nikodým property.  \\

Theorem \ref{Theorem.Map.Phi} together with some standard constructions in descriptive set theory of separable Banach spaces allows us to conclude that $\mathrm{CC}_E$ is complete analytic for all infinite dimensional $E\in \SB$ (Theorem \ref{Thm.main.general.result.all.E}). Before getting to the complete result, we first highlight an immediate corollary of Theorem \ref{Theorem.Map.Phi}. As we explain below, the proof of the general result splits into two parts:   spaces satisfying the hypothesis in this corollary and the rest.  For that, we will consider a smaller subcollection of $\mathcal C$. Precisely, we want to apply Theorem \ref{Theorem.Map.Phi}  so that the elements given by the ill-founded trees do not have all of the properties in $\mathcal C$.

\begin{corollary}\label{CorCCE.notSchur.NotAP}
Let $\mathcal {C}_c$ denote the subcollection of $\mathcal C$ consisting of properties that are inherited by complemented subspaces. Let $E$ be a separable Banach space which does not have at least one of the properties in $\mathcal C_c$.  Then $\mathrm{CC}_E$ is complete analytic.
\end{corollary}

\begin{proof}
The analyticity of $\mathrm{CC}_E$  is straightforward regardless of the Banach space $E$ and details are provided in  Proposition \ref{Prop.Containing.Complemented.is.Analytic}. For it to be complete analytic,  notice that the map  $\Phi\colon \Tr\to \SB$ satisfies $\Phi^{-1}(\mathrm{CC}_E)=\IF$. Indeed, if $\Phi(T)$ contained a complemented copy of $E$ for some $T\in \WF$, then $E$ would have all properties in $\mathcal C_c$, a contradiction.
\end{proof}

 Corollary \ref{CorCCE.notSchur.NotAP} applies to a very large class of spaces. For instance, it applies to any separable Banach space $E$ without the approximation property or without the Schur property.  By Rosenthal's $\ell_1$-theorem (\cite[The Main Theorem]{Rosenthal1974PNAS}),  a Banach space with the Schur property must contain $\ell_1$ \emph{hereditarily} in the sense that all of its infinite dimensional subspaces contain isomorphic copies of $\ell_1$ ---  this makes having the Schur property alone already a rather rare phenomenon. While not directly relevant to our results, it is worth pointing out that  the  Schur property has higher complexity than analytic or coanalytic, see  \cite[Theorem 1.3]{Kurka2018RACSAM}. 

 \begin{remark} \label{Remark}
The class of Banach spaces $E$ which have all properties in $\mathcal{C}_c$ seems so small that it is worth explaining why it is certainly not empty. For that, we recall a construction of Figiel, Johnson, and Pe{\l}czy\'nski: let $X$ be a subspace of $\ell_1$ without the approximation property (\cite{Szankowski1978Israel}) and $Z$ be the $\ell_1$-sum of a sequence  $(X_n)_n$   of finite dimensional subspaces of $X$ dense in its Banach–Mazur compactum. For each $n\in\N$, there is a finite codimensional subspace $Y_n$ of $Z$ which does not have   BAP with constant $n$  (see \cite[Corollaries 1.11 and 1.13]{FigielJohnsonPelczynski2011Israel}). If $E$ is the $\ell_1$-sum of all $(Y_n)_n$, then it is clear that it fails BAP; otherwise each $Y_n$, being $1$-complemented in $E$, would have BAP with a uniform constant. Moreover,  $E$ has all properties in $\mathcal C_c$:  each $Y_n$ is itself isomorphic to an $\ell_1$-sum of finite dimensional spaces. So, as the properties in $\mathcal C_c$ are satisfied by the reals and are  stable under $\ell_1$-sums, we conclude that each $Y_n$ satisfies all properties in $\mathcal C_c$. Being an $\ell_1$-sum of $(Y_n)_n$, the same holds true for  $E$.
\end{remark}

 We are then left to understand the complexity of $\mathrm{CC}_E$ for an infinite dimensional separable Banach space $E$ which has all  properties in $\mathcal C_c$.  Lemma \ref{Lemma.Fin.Sum} provides the main trick to deal with such spaces; we give a short overview of it now. For such a Banach space $E$, we consider the isomorphically invariant  Banach space property $\mathcal P_E$ of all Banach spaces $Y$ such that 
 \[\forall Z\in \SB, \ E\overset{c}{\longhookrightarrow} Y\oplus Z\ \text{ implies }\ \exists F\in \SB_{<\infty} \ \text{ such that }\ E\overset{c}{\longhookrightarrow} F\oplus Z,\]
where $\SB_{<\infty}$ denotes the spaces in $\SB$ with finite dimension. Letting $Z=\{0\}$, it follows that $E$ does not have $\mathcal P_E$. Therefore, $\mathcal P_E$ is not in $\mathcal C_c$  and it easily follows that $\mathcal P_E$ cannot be closed under  $\ell_1$-sums. We use this to find a sequence $(E_n)_{n=1}^\infty $ in $\SB$ such that $E\overset{c}{\longhookrightarrow}(\bigoplus_nE_n)_{\ell_1}$ but $E$ is not isomorphic to a complemented subspace of a finite sum of elements in $(E_n)_n$ with $E_1$ appearing  only once in this sum (see Lemma \ref{Lemma.Fin.Sum} for details). 

Once the sequence of spaces $(E_n)_{n=1}^\infty$ is chosen,    a fairly standard tool in descriptive set theory of separable Banach spaces is the last ingredient to obtain our main theorem: we
construct  $\ell_2$-tree sums over  $\ell_1$-sums of $(E_n)_n$. This construction will provide a Borel map from $\Tr$ into $\SB$ taking well-founded trees to Banach spaces without $E$ as a complemented subspace and ill-founded trees to Banach spaces having $E$ as a complemented subspace. 

\begin{theorem}
\label{Thm.main.general.result.all.E} For any infinite dimensional  separable Banach space $E$, the set $\mathrm{CC}_E$ is complete analytic.
\end{theorem}

We now turn to a few other simple consequences of  Theorem \ref{Theorem.Map.Phi}. Intuitively, the next corollary shows that certain potentially rather small analytic subsets of $\SB$ must in fact be quite large. Precisely,  we have the following:

\begin{corollary}\label{Cor.Analytic.Sub.universal}
Let $\mathbb A\subseteq \SB$ be an analytic subset so that 
\[\bigcap_{\mathcal P\in \mathcal C_c} \left\{X\in \SB\mid X\text{ has }\mathcal P\right\}\subseteq \mathbb A.\]  Then, for all $E\in \SB$, there is  $X\in \mathbb A$ such that $ E\overset{c}{\longhookrightarrow }X$.
\end{corollary}

\begin{proof}
    Let $E\in \SB$ and pick $\Phi\colon \Tr\to \SB$ as in Theorem \ref{Theorem.Map.Phi} for this $E$. By hypothesis  $\WF\subseteq \Phi^{-1}(\mathbb A)$. Therefore, as $\Phi^{-1}(\mathbb A)$ is analytic and $\WF$ is not, there must be $T\in \Phi^{-1}(\mathbb A)\setminus \WF$. So, $\Phi(T)$ is in $\mathbb A$ and, by Theorem \ref{Theorem.Map.Phi}, it contains a complemented copy of $E$.
\end{proof}

Corollary \ref{Cor.Analytic.Sub.universal} contrasts with an old result of Johnson and Szankowski which says that there is no single separable Banach space containing complemented copies of all separable Banach spaces (\cite[Theorem A]{JohnsonSzankowski1976Studia}).\\

Corollary \ref{CorCCE.notSchur.NotAP} deals with the complexity of containing a single given space complementably. For properties in $\mathcal C_c$ whose codings in $\SB$ are coanalytic such as 
\[\AP=\left\{X\in\SB \mid X \text{ has the approximation property}\right\},\]
 we also obtain the following.

\begin{corollary}\label{Corollary.CCE.anyE.CA}
The subset \[\bigcup_{E\in \SB\setminus \AP} \mathrm{CC}_E=\left\{X\in \SB\mid \exists E\in\SB\setminus \AP,\ E\overset{c}{\longhookrightarrow} X\right\}\]    is complete analytic. 
\end{corollary}

\begin{proof}
    The proof is the same as that of Corollary \ref{CorCCE.notSchur.NotAP} with the extra ingredient that $\SB\setminus \AP$ is analytic  (see Proposition \ref{ThmAPisCoanalytic} below or \cite[Theorem 4.1]{smith2026Studia}).
\end{proof}

Finally, Theorem \ref{Theorem.Map.Phi} also provides a completely alternative proof of a recent beautiful result of Smith which showed that   $\AP$ is complete coanalytic  (\cite[Theorem 4.1]{smith2026Studia}).

\begin{corollary}\label{Cor.Smith}
    The coding for the class of separable Banach spaces with the approximation property, $\AP$,
    is complete coanalytic.
\end{corollary}

\begin{proof}
We show that $\AP$ is coanalytic in Proposition \ref{ThmAPisCoanalytic}; see also the discussion right after this proof for more context on this and \cite{smith2026Studia}. As for complete coanalyticity, this is immediate from Theorem \ref{Theorem.Map.Phi} by choosing a Banach space $E$ without the approximation property, which exists by the work of Enflo (see \cite[Theorem 1]{Enflo1973Acta}).   
\end{proof}

We finish this introduction by explaining the difference between our approach and that of  Smith. The first difference, which is rather mild, is that Smith does not consider the coding $\SB$ for the class of separable Banach spaces but instead he works with a coding, denoted $\mathcal B$, which is based on coding all possible norms that the vector space of finitely supported functions on $\N$ can have. This difference should be seen more as a cosmetic difference than anything else. The place where our proofs actually diverge is Smith's heavy usage of Lipschitz-free spaces in the construction of his Borel reduction. Without getting into the gory details, Smith's reduction consists of a Borel function which, for a given $T\in \Tr$, constructs a separable metric space $M_{\Delta(T)}$ and then assigns to it its Lipschitz-free space $\mathcal F(M_{\Delta(T)})$. As the final spaces in this reduction are Lipschitz-free spaces, one needs either new ideas or to employ significant results in this area to obtain any corollary other than Corollary \ref{Cor.Smith} and Corollary \ref{Corollary.CCE.anyE.CA}. As the reader will see below, the proof of Theorem \ref{Theorem.Map.Phi} is quite direct and natural, avoiding any technicalities of Lipschitz-free spaces and their approximation properties. This explains the difference in our approach to obtaining that $\AP$ is \emph{complete} coanalytic. There is also a significant difference in the proof we present here for $\AP$ being coanalytic, but the difference now changes in nature. Smith's proof in this case is elementary and makes no use of any other results; as a consequence, the proof is quite long and technical. Our proof, on the other hand, is very short, but uses already established facts about descriptive set theory of Banach spaces. More precisely, it uses a Borel parametrization of the dual of separable Banach spaces by the second named author obtained in  \cite[Theorem 1.3]{Braga2015AIFourier} --- we recall this in   Theorem \ref{ThmDualityPairing} below.

\section{Complexity upper bounds}

This section contains the  upper estimates needed for Corollaries \ref{CorCCE.notSchur.NotAP} and \ref{Cor.Smith}. Precisely, we show that $\mathrm{CC}_E$ is analytic for all $E\in \SB$ and that $\AP$ is coanalytic. The former is completely standard and  the latter  makes use of a Borel parametrization of the duals of separable Banach spaces studied in \cite{Braga2015AIFourier}.

\subsection{Containing a given subspace complementably is analytic}
We recall some standard notation first: $\N^0=\{\emptyset\}$ and  $\N^{<\infty}=\bigcup_{n=0}^\infty \N^n$. So $\N^{<\infty}$  denotes the set of all finite tuples of elements of  $\N$. We define $\Q^{<\infty}$ analogously.

\begin{proposition}\label{Prop.Containing.Complemented.is.Analytic}
Let $E\in \SB$. Then $\mathrm{CC}_E$ is analytic.
\end{proposition}

\begin{proof}
    First recall that 
    \[\mathrm{Iso}=\left\{(Y,X)\in \SB\times \SB\mid Y\ \text{ is isomorphic to }\ X \right\}\]
    is analytic (\cite[Section 2.1.1(P7)]{Dodos2010LectureNotes}) and that 
    \[\mathrm{SubSp}=\left\{(Y,X)\in \SB\times\SB\mid Y\subseteq X\right\}\]
    is Borel  (\cite[Section 2.1.1(P1)]{Dodos2010LectureNotes}). Let 
    \[A=\{(Y,X)\in \mathrm{SubSp}\mid Y\ \text{ is complemented in  }\  X\}\] and let $\pi\colon \SB\times \SB\times \SB\to \SB$ be the projection onto the third coordinate. Therefore, since we have  
    \[\mathrm{CC}_E=\pi\Big((\{E\}\times \SB\times \SB)\cap( \mathrm{Iso}\times \SB)\cap (\SB\times A)\Big),\]
     we only need to notice that $A$ is analytic. For this, let $(d_n\colon \SB\to C[0,1])_n$ be the Kuratowski--Ryll-Nardzewski selectors, i.e., each $d_n$ is Borel and $(d_n(X))_n$ is dense in $X$ for all $X\in \SB$ (\cite[12.13]{KechrisBook1995}).
 Then, for $(Y,X)\in \mathrm{SubSp}$, it is immediate that
\begin{align*}(Y,X)
 \in & A\ \\
 \Leftrightarrow\ &\exists (n_i)_i,(m_i)_i\in \N^{<\infty}\cup \N^\N, \exists C>0, \forall (a_i)_{i=1}^k,(b_i)_{i=1}^\ell\in \Q^{<\infty},\\
 &\{d_{n_i}(Y)\}_{i} \text{ is linearly independent and has dense span in }Y,\\
  &\{d_{n_i}(Y),d_{m_j}(X)\}_{i,j} \text{ is linearly independent and has dense span in }X,\\
  &\text{and }\left\|\sum_{i=1}^ka_id_{n_i}(Y)\right\|\leq C\left\|\sum_{i=1}^ka_id_{n_i}(Y)+\sum_{i=1}^\ell b_id_{m_i}(X)\right\|.
 \end{align*}
 Here $k$ and $\ell$ range only up to the lengths of $(n_i)_i$ and $(m_i)_i$, respectively, when these sequences are finite. Since the conditions on the right-hand side above are   Borel, this shows $A$ is analytic. 
\end{proof}

 \subsection{The approximation property is coanalytic}
  \label{SectionCoanalytic}

\begin{proposition}\label{ThmAPisCoanalytic}
    The standard coding for the class of separable Banach spaces with the approximation property, $\mathrm{AP}$, is coanalytic.
\end{proposition}

In order to prove Proposition \ref{ThmAPisCoanalytic}, we  make use of a coding for the dual of separable Banach spaces and the dual pairing. For the readers'  convenience, we recall this result below. Given a Banach space $X$, $B_X$ denotes its closed unit ball. Given a Polish space $X$, we consider  
\[\mathcal F(X)=\{F\subseteq X\mid F\text{ is closed}\}\]
endowed with the Effros-Borel $\sigma$-algebra, i.e., the  $\sigma$-algebra generated by 
\[\{F\in \mathcal F(X)\mid F\cap U\neq \emptyset\},\]
where $U$ varies over all open subsets of $X$. 
This makes $\mathcal F(X)$ into a  standard Borel space (see \cite[Sections 4.F and 12.C]{KechrisBook1995}). Let also  
\[\mathcal K(X)=\{K\in \mathcal F(X)\mid K\text{ is compact}\}.\]
Then, $\mathcal K(X)$ is a Borel subspace of $\mathcal F(X)$ and, therefore, it is also a standard Borel space (see \cite[Sections 4.F and 12.C]{KechrisBook1995} for details). 

In the next theorem, $B_{\ell_\infty}$ is considered endowed with the weak$^*$ topology, which makes it into a   Polish space. The restriction of this topology to a compact subset of $B_{\ell_\infty}$ is also referred to as the weak$^*$ topology of this subset.

\begin{theorem}\emph{(\cite[Theorem 1.3 and Lemma 3.2]{Braga2015AIFourier}).}
 There exists a Borel map $\Theta\colon \SB \to \mathcal K(B_{\ell_\infty})$ such
that, for each $X \in \SB$, $X^*$ is linearly isometric to $\mathrm{span}\{\Theta(X)\}$ and the restriction of this isometry to $B_{X^*}$ has image $ \Theta(X)$.
Moreover, setting
\[\mathbb A = \{(X, x^*, x
) \in \SB \times B_{\ell_\infty} \times C[0,1] \mid x\in  X,\ x^* \in\Theta(X)\},\]
there exists a Borel map $\langle \cdot, \cdot\rangle_{(\cdot)}\colon \mathbb A \to \R$ such that, for each $X \in  \SB$,
\begin{enumerate}
    \item\label{ThmDualityPairing.Item1} $\langle \cdot, \cdot\rangle_{X}$ is norm continuous,
\item\label{ThmDualityPairing.Item2} $ x^*\in  \Theta(X)\to \langle x^*, \cdot\rangle_{X}\in B_{X^*} $ is a surjective isometry considering $\Theta(X)$ endowed with the metric inherited from ${\ell_\infty}$, and 
\item \label{ThmDualityPairing.Item3} $ x^*\in  \Theta(X)\to \langle x^*, \cdot\rangle_{X}\in B_{X^*} $ is a homeomorphism considering   $\Theta(X)$ and  $B_{X^*}$ endowed with their    weak$^*$ topologies.
\end{enumerate}\label{ThmDualityPairing}
\end{theorem}

\begin{remark}
Items \eqref{ThmDualityPairing.Item1} and \eqref{ThmDualityPairing.Item2} of Theorem \ref{ThmDualityPairing} are precisely \cite[Theorem 1.3]{Braga2015AIFourier} while item  \eqref{ThmDualityPairing.Item3}   is a consequence of \cite[Lemma 3.2]{Braga2015AIFourier}. 
\end{remark}

\begin{proof}
    [Proof of Proposition \ref{ThmAPisCoanalytic}]
\setlength{\emergencystretch}{2em}%
Once again we use the Borel selectors given by the Kuratowski--Ryll-Nardzewski Selection Theorem (see \cite[12.13]{KechrisBook1995}). Precisely, fix sequences \[(S_n\colon \mathcal F(C[0,1])\to C[0,1])_{n\in \N}\ \text{ and }\ (V_n\colon\mathcal K( B_{\ell_\infty})\to B_{\ell_\infty})_{n\in \N}\]  of Borel maps such that 
$(S_n(X))_{n\in\N}$ is dense in $X$, for all nonempty $X\in \mathcal F(C[0,1])$, and $(V_n(K))_{n\in\N}$ is dense in $K$, for all nonempty $K\in \mathcal K(B_{\ell_{\infty}})$. Moreover, let $\Theta\colon \SB\to \mathcal K(B_{\ell_\infty})$ be the map given by Theorem \ref{ThmDualityPairing}. 

Letting $\mathcal K$ denote the elements of  $\mathcal K(C[0,1])$ containing $0$, we have that 
   \begin{align*}
\mathrm{AP}=&\bigcap_{\eps\in \Q_{>0}}         \bigcap_{K\in \mathcal K}\bigcup_{k\in\N}\bigcup_{\substack{ n_1,\ldots, n_k\in \N\\ m_1,\ldots, m_k\in \N}} \bigcap_{n\in\N}&\\
&\left\{X\in \SB\mid \left\|S_n(K\cap X)-\sum_{i=1}^k\langle V_{m_i}(\Theta(X)), S_n(K\cap X)\rangle_{X}S_{n_i}(X)\right\|\leq \eps\right\}.
    \end{align*}
While the converse implication above should be  clear, maybe a  couple of words are in order to justify the forward implication. This follows since if $U\colon X\to X$ is a finite rank operator, then there are $k\in\N$, $x_1,\ldots, x_k\in X$, and $x^*_1,\ldots,x^*_k\in B_{X^*}$ such that $U=\sum_{i=1}^k\langle x^*_i,\cdot\rangle x_i$. As $(S_{n}(X))_n$ is dense in $X$, $U$ can be arbitrarily well approximated by operators of the form $\sum_{i=1}^k\langle x^*_i,\cdot\rangle S_{n_i}(X)$ for an appropriate choice of $n_1,\ldots,n_k$ in $\N$. Moreover, for a given compact $K\subseteq X$, as $(V_n(\Theta(X)))_n$ is dense in $\Theta(X)$ with respect to the weak$^*$ topology, we can also replace $x^*_1,\ldots,x^*_k$ by elements of the form $V_{m_1}(\Theta(X)), \ldots, V_{m_k}(\Theta(X))$ for some $m_1,\ldots, m_k$ in $\N$. 

Finally, since the maps $(S_n)_{n\in\N}$ and $(V_n)_{n\in\N}$ are Borel, the subsets on the right-hand side of the previous displayed equation above are all Borel. Therefore, since the only non-Borel quantifier above is the intersection over all $K\in \mathcal K(C[0,1])$, this shows that $\AP$ is coanalytic.
\end{proof}

\section{Our Borel reduction}\label{SectionCompleteCoanalytic}

The goal of this section is to prove Theorem \ref{Theorem.Map.Phi}. We start by recalling some basic terminology and notation which will be used below. Throughout, we let $\N=\{1,2, 3,\ldots\}$, $\N_0=\{0\}\cup \N$. Given a set $S$, we let $\ell_1(S)$ denote the Banach space of absolutely summable families $(\lambda_i)_{i\in S}$ of real numbers endowed with the $\ell_1$-norm \[\|(\lambda_i)_i\|=\sum_{i\in S}|\lambda_i|.\] We denote the canonical Schauder basis of $\ell_1(S)$ by $(\delta_{i})_{i\in S}$, i.e., each $\delta_i$ is the $S$-indexed family of real numbers with $1$ in its $i$-th coordinate and $0$ in all others. If $S=\N_0$, we simply write $\ell_1$ for $\ell_1(\N_0)$.

In what follows below, the sets $S$ for which $\ell_1(S)$ is considered will be trees of natural numbers. We quickly recall the necessary terminology regarding these trees now.  Given a nonempty tuple $\bar n=(n_1,\ldots, n_s)\in \N^{<\infty}$, the \emph{length of $\bar n$}, denoted by $|\bar n|$, is $s$; if $\bar n=\emptyset$, the \emph{length of $\bar n$}, still denoted by $|\bar n|$, is $0$. If $\bar n=(n_1,\ldots, n_s),\bar m=(m_1,\ldots, m_k)\in \N^{<\infty}$, we write  $\bar n\preceq \bar m$ if $s\leq k$ and $n_i=m_i$ for all $i\leq s$. A subset  $T\subseteq \N^{<\infty}$ is called a  \emph{tree} if for all $\bar n\in T$, we have that $(n_1,\ldots, n_i)\in T$ for all $0\leq i\leq |\bar n|$, where    $(n_1,\ldots, n_i)=\emptyset$ in case  $i=0$.  The set of all trees is denoted by $\mathrm{Tr}$ and is endowed with the subspace topology inherited from $2^{\N^{<\infty}}$. An infinite tuple $\beta=(n_i)_{i=1}^\infty$ of elements of $\N$ is called a \emph{branch} of $T$ if $\beta_{|i}=(n_1,\ldots, n_i)\in T$ for all $i\in \N$. The set of all branches of $T$ is denoted by $[T]$. A tree $T$  is called \emph{well-founded} if it has no branches, otherwise $T$ is called \emph{ill-founded}. The set of all well-founded trees on $\N$ is denoted by $\WF$ and the set of all ill-founded trees on $\N$ is denoted by $\IF$. The sets $\IF$ and $\WF$ are complete analytic and complete coanalytic, respectively (\cite[Theorem 27.1]{KechrisBook1995}).

Given a tree $T$  and a branch $\beta \in [T]$, we let $\ell_1(\beta)$ be the Banach space described above by identifying $\beta$ with the tree $\{\beta_{|i}\mid i\in \N_0\}$. Clearly, the operator $I_\beta\colon \ell_1(\beta)\to \ell_1$ sending each  $\delta_{\beta_{|i}}\in \ell_1(\beta)$, $i\in \N_0$,  to  $\delta_i\in \ell_1$ defines a canonical linear surjective isometry. For each operator  $P\colon \ell_1\to E$, where $E$ is a  Banach space,  and each  branch $\beta=(n_i)_{i=1}^\infty\in [\N^{<\infty}]$, let $P_\beta\colon \ell_1(\beta)\to E$ be the operator  induced by $P$ under the  canonical identification $  I_\beta\colon \ell_1(\beta)\to \ell_1$, i.e., \begin{equation}\label{Eq.Pbeta}
P_\beta= P\circ I_\beta.\end{equation}

For each such $P\colon \ell_1\to E$,   we let 
\[Z_P=\overline{\mathrm{span} \left\{\ker(P_{\beta})\mid \beta\in [\N^{<\infty}]\right\}}^{\ell_1(\N^{<\infty})}\]
and, given $T\in \Tr$, we define 
\[X_{T,P}=\overline{(\ell_1(T)+Z_P)}^{\ell_1(\N^{<\infty})}/Z_P.\]
In particular, $X_{\emptyset,P}=\{0\}$ and $X_{\N^{<\infty},P}=\ell_1(\N^{<\infty})/Z_P$. Also, for trees $T\subseteq T'$, we have that $X_{T,P}$ is a subspace of $X_{T',P}$. In particular, each $X_{T,P}$ is a subspace of $X_{\N^{<\infty},P}$.

Recall, as introduced in the introduction, we let $\mathcal C$ denote the collection of all isomorphically invariant Banach space properties which are satisfied by the zero vector space and the reals and are closed under $\ell_1$-sums.

\begin{theorem}\label{TheoremWFhasAP}
   Let $T\in \WF$, $E$ be a Banach space, and  $P\colon \ell_1\to E$ be an operator. Then the Banach space $X_{T,P}$ constructed above  has all properties in  $\mathcal C$. 
\end{theorem}

The concept of the \emph{order} of a tree will be needed for the proof of Theorem \ref{TheoremWFhasAP}. Recall, given $T\in \WF$, we let
\[T'=\{\bar n\in T\mid \exists m\in \N \ \text{ with }\ 
 \bar n^\smallfrown (m)\in T\}.\] We  then use transfinite recursion to define $T^\alpha$, for $\alpha$ a countable ordinal,  as follows: first, let $T^0=T$; for any $\alpha$ smaller than the first uncountable ordinal $\omega_1$, we let
 \[T^{\alpha+1}=(T^\alpha)'.\]
If $0<\alpha<\omega_1$ is a limit ordinal, i.e., a nonzero ordinal which is not of the form $\beta+1$ for any ordinal $\beta$, we then let
\[T^\alpha=\bigcap_{\beta<\alpha}T^\beta.\]
As $T\in \WF$, $T^\alpha$ is empty for $\alpha<\omega_1$ big enough. The \emph{order of $T$}, denoted by $o(T)$, is the smallest $\alpha<\omega_1$ such that $T^\alpha=\emptyset$.

\begin{proof}[Proof of Theorem \ref{TheoremWFhasAP}]
 The proof proceeds by transfinite induction on the order of trees. First notice that  if $T=\emptyset$, then $X_{T,P}=\{0\}$. Also, if  $o(T)=1$, then $T=\{\emptyset\}$ and    $X_{T,P}$ has dimension at most one. In either case, $X_{T,P}$ has all properties in $\mathcal C$.

Fix a countable ordinal $\alpha\in(1,\omega_1)$ and suppose the assertion holds for all trees of order smaller than $\alpha$, all Banach spaces $E$, and all operators $P\colon \ell_1\to E$. Fix now a tree $T$ with order $\alpha$, an operator  $P\colon \ell_1\to E$, and let us show that $X_{T,P}$ has all properties in  $\mathcal C$. For that, let
\[M=\{m\in\N\mid (m)\in T\},\]
and, for each $m\in M$, let
\begin{equation}\label{Eq.Tbarm.}
T_m=\{\bar n\in\N^{<\infty}\mid (m)^\smallfrown\bar n\in T\}.\end{equation}
In words, each $T_m$ is a tree which looks like the subset of $T$ happening after $(m)$. As $o(T)>1$, $M\neq\emptyset$, and
\begin{equation}\label{Eq.Order.Tree.proof}
 o(T_m)<o(T)\quad\text{ for all }m\in M.
\end{equation}

Let $V=\mathrm{span}\{P(\delta_0)\}\subseteq E$ and let $Q\colon\ell_1\to E/V$ be the bounded operator given by
\[Q(\delta_i)=P(\delta_{i+1})+V\quad\text{ for all }i\in\N_0.\]
By \eqref{Eq.Order.Tree.proof}, the induction hypothesis applies to $Q$ and each $T_m$. That is, each $X_{T_m,Q}$ has all properties in $\mathcal C$.

As $\emptyset\in T$, $X_{\{\emptyset\},P}$ is a subspace of $X_{T,P}$. The result will follow once we show that
\begin{equation}\label{Claim.left.behind}
X_{T,P}/X_{\{\emptyset\}, P} \cong
\left(\bigoplus_{m\in M}X_{T_m,Q}\right)_{\ell_1}.
\end{equation}
Indeed,  the induction hypothesis together with \eqref{Claim.left.behind} implies that $X_{T,P}/X_{\{\emptyset\}, P}$   has all properties in $\mathcal C$.  Moreover, as $X_{\{\emptyset\}, P}$ has dimension at most one, it also has all properties in $\mathcal C$ and  it is complemented in $X_{T,P}$. So, $X_{T,P}$ is isomorphic to the direct sum $X_{\{\emptyset\}, P}\oplus(X_{T,P}/X_{\{\emptyset\}, P} )$ and, in particular, it also has all properties in $\mathcal C$.

Let us show \eqref{Claim.left.behind} holds. For each $m\in\N$, let $\iota_m$ denote the canonical inclusion of  $\ell_1(\N^{<\infty})$ into the $m$-th coordinate of  $(\bigoplus_{m\in\N}\ell_1(\N^{<\infty}))_{\ell_1}$. Let 
\[D\colon\ell_1(\N^{<\infty})\longrightarrow
\left(\bigoplus_{m\in\N}\ell_1(\N^{<\infty})\right)_{\ell_1}\]
be the surjective operator given by letting 
\[D(\delta_\emptyset)=0\ \text{ and }\ 
D(\delta_{(m)^\smallfrown\bar n})=\iota_m(\delta_{\bar n})\]
for all $m\in\N$ and all $\bar n\in \N^{<\infty}$. So, $\ker(D)=\ell_1(\{\emptyset\})$ and $D$ induces an   isomorphism
\begin{equation}
   \label{Eq.D.ind.iso}
   \ell_1(\N^{<\infty})/\ell_1(\{\emptyset\})\longrightarrow
\left(\bigoplus_{m\in\N}\ell_1(\N^{<\infty})\right)_{\ell_1}.
\end{equation}

Notice that 
\begin{equation}\label{Eq.DimKernels}D(\ker(P_{(m)^\smallfrown\beta}))=\iota_m(\ker(Q_\beta))\end{equation}
for all $m\in\N$ and all branches $\beta=(n_i)_{i=1}^\infty\in [\N^{<\infty}]$. Indeed, every element in $\ell_1((m)^\smallfrown\beta)$ can be written as
\[a\delta_\emptyset+
\sum_{i=0}^\infty b_i\delta_{(m)^\smallfrown\beta_{|i}}\]
for some  $a\in\R$ and  $(b_i)_{i=0}^\infty\in\ell_1$. By the formula of $P_{(m)^\smallfrown\beta}$, this element belongs to $\ker(P_{(m)^\smallfrown\beta})$  precisely when
\[aP(\delta_0)+\sum_{i=0}^\infty b_iP(\delta_{i+1})=0.\]
For a given $(b_i)_{i=0}^\infty \in \ell_1$, such an $a$ exists if and only if 
$\sum_{i=0}^\infty b_iP(\delta_{i+1})\in V$, which is equivalent to  $\sum_{i=0}^\infty b_i\delta_{\beta_{|i}}\in\ker(Q_\beta)$. This proves \eqref{Eq.DimKernels}.

Since $Z_P$ is closed and $\ell_1(\{\emptyset\})$ is finite dimensional, $\ell_1(\{\emptyset\})+Z_P$ is closed. As $D$ is the quotient by $\ell_1(\{\emptyset\})$ followed by an isometry, $D(Z_P)$ is also closed. Therefore, taking closed linear spans, \eqref{Eq.DimKernels} implies that 
\[D(Z_P)=\left(\bigoplus_{m\in\N}Z_Q\right)_{\ell_1}.\]
This shows that  the   isomorphism in \eqref{Eq.D.ind.iso} induces an isomorphism
\begin{equation}\label{Eq.isomorphism.2}\ell_1(\N^{<\infty})/ (\ell_1(\{\emptyset\})+Z_P)
\cong
\left(\bigoplus_{m\in\N}\ell_1(\N^{<\infty})\right)_{\ell_1}
\bigg/
\left(\bigoplus_{m\in\N}Z_Q\right)_{\ell_1}.\end{equation}
As the left-hand side and the right-hand side of \eqref{Eq.isomorphism.2} are canonically isomorphic to 
\begin{align*}
X_{\N^{<\infty},P}/X_{\{\emptyset\},P}
  \ \text{ and }\  \left(\bigoplus_{m\in\N}X_{\N^{<\infty},Q}\right)_{\ell_1},
\end{align*}
respectively, we obtain an isomorphism 
\begin{equation}\label{Eq.the.isomorphism.3}
G\colon     X_{\N^{<\infty},P}/X_{\{\emptyset\},P}\to \left(\bigoplus_{m\in\N}X_{\N^{<\infty},Q}\right)_{\ell_1}.
\end{equation}

Finally, notice that the isomorphism $G$ in \eqref{Eq.the.isomorphism.3} restricts to an isomorphism witnessing that \eqref{Claim.left.behind} holds. Indeed, for each $m\in \N$ and $\bar n\in \N^{<\infty}$,  $G$ sends the equivalence class of $\delta_{(m)^\smallfrown\bar n}+Z_P$ in  $X_{\N^{<\infty},P}/X_{\{\emptyset\},P}$ to the copy of  $\delta_{\bar n}+Z_Q$ in the $m$-th coordinate of its codomain. Therefore, 
\[G\left(X_{T,P}/X_{\{\emptyset\}, P}\right)=
\left(\bigoplus_{m\in M}X_{T_m,Q}\right)_{\ell_1}
\] and we are done.
 \end{proof}

\begin{theorem}\label{ThmIFnotAP}
 Let $E$ be a separable Banach space and $P\colon \ell_1\to E$ be a surjective operator such that its induced map $\ell_1/\ker(P)\to E$ is an isometry.  Let $T\in \IF$. Then, the Banach space $X_{T,P}$ described above contains an isometric copy of $E$ as a $1$-complemented subspace.
\end{theorem}

\begin{proof}
As $T$ is ill-founded, we can fix a branch $\beta\in [T]$. Define 
\[Q_\beta\colon \ell_1({\N^{<\infty}})\to \ell_1(\beta)\]
by letting 
\[Q_\beta(\delta_{\bar n})=\delta_{\beta_{||\bar n|}} \ \text{ for all }\ \bar n\in \N^{<\infty}.\]
Clearly, $Q_\beta$ is a bounded operator with norm  $1$. Moreover, it is also immediate that 
\[Q_\beta(\ker(P_\gamma))\subseteq \ker( P_\beta)\ \text{ for all }\ \gamma\in \left[\N^{<\infty}\right].\]
Therefore, as $Z_P$ is the closure of the span of all such kernels, we conclude that \[Q_\beta(Z_P)\subseteq \ker(P_\beta).\]
So,  $Q_\beta$ induces a bounded operator 
\[\tilde Q_\beta\colon \ell_1(\N^{<\infty})/Z_P\to \ell_1(\beta)/\ker(P_\beta)\]
with norm at most $1$.

On the other hand, as $\ker(P_\beta)\subseteq Z_P$,  the inclusion  $i\colon \ell_1(\beta)\to \ell_1(T)$ 
 induces a map 
$\tilde i\colon \ell_1(\beta)/\ker(P_\beta)\to X_{T,P}$
such that 
\[\tilde Q_\beta\circ \tilde i=\mathrm{Id}_{\ell_1(\beta)/\ker(P_\beta)}.\]
This shows that $\tilde i$ is an isometric embedding and that 
${\tilde i\circ   \tilde{Q}_{\beta}}_{|X_{T,P}}$ is a projection of norm at most $1$ of $X_{T,P}$ onto $\tilde i(\ell_1(\beta)/\ker(P_\beta))$.  As $E$ is isometric to  $\ell_1(\beta)/\ker(P_\beta)$, we conclude that $E$   is isometric to  a $1$-complemented  subspace of $X_{T,P}$.
\end{proof}

We are ready to prove the main result of these notes.

\begin{proof}
[Proof of Theorem \ref{Theorem.Map.Phi}]  By Theorems \ref{TheoremWFhasAP} and \ref{ThmIFnotAP}, it is enough to show that, given a separable Banach space  $E$ and a quotient map $P\colon \ell_1\to E$, there is a Borel assignment $\varphi\colon \Tr\to \SB$ such that $\varphi(T)$ is isometric to $X_{T,P}$ for all $T\in \Tr$. Although this sort of construction is standard in the specialized literature (cf.\ \cite[Lemma 2.4]{Bossard2002Fund}), for lack of a precise reference, we present the details below.

Pick $W\in \SB$  linearly isometric to $\ell_1(\N^{<\infty})/Z_P$ and let $v\colon \ell_1(\N^{<\infty})/Z_P\to W$ be a surjective linear isometry. Since each $X_{T,P}$ can be canonically seen as a closed subspace of $\ell_1(\N^{<\infty})/Z_P$, we can define   $\varphi\colon \Tr\to \SB$ by letting  \[\varphi(T)=v\left[X_{T,P}\right] \ \text{ for all }\ T\in \Tr.\]
Clearly, $\varphi(T)$ is isometric to $X_{T,P}$ for all $T\in \Tr$ as desired. 

We are left to notice that $\varphi$ is Borel. For that, let $U\subseteq C[0,1]$ be an open set and let us show that 
$\{T\in \Tr\mid \varphi(T)\cap U\neq \emptyset\}$
is Borel. Let 
\[c_{00}(\N^{<\infty},\Q)=\left\{(\lambda_{\bar n})_{\bar n\in \N^{<\infty}}\in \Q^{\N^{<\infty}}\mid |\{\bar n\in \N^{<\infty}\mid \lambda_{\bar n}\neq 0\}|<\infty\right\}.\]
Notice that $\varphi(T)\cap U\neq \emptyset$ if and only if there is $(\lambda_{\bar n})_{\bar n\in \N^{<\infty}} \in c_{00}(\N^{<\infty},\Q)$ such that  $v(\sum_{\bar n\in \N^{<\infty}} \lambda_{\bar n}\delta_{\bar n}+Z_P)\in U$ and $\lambda_{\bar n}= 0$ for all $\bar n \not\in T$.   Therefore, letting 
\[I=\left\{(\lambda_{\bar n})_{\bar n\in \N^{<\infty}}\in c_{00}(\N^{<\infty},\Q)\mid v\left(\sum_{\bar n\in \N^{<\infty}} \lambda_{\bar n}\delta_{\bar n}+Z_P\right)\in U\right\},\]
we have that 
\[\{T\in \Tr\mid \varphi(T)\cap U\neq \emptyset\}=\bigcup_{(\lambda_{\bar n})_{\bar n\in \N^{<\infty}}\in I}\bigcap_{\substack{\bar n\in\N^{<\infty}, \\
\lambda_{\bar n}\neq 0}} \left\{T\in \Tr\mid \bar n\in T\right\}. \]
As all sets on the right-hand side above are Borel and the indices in the union and intersection are countable, this shows that  the set on the left-hand side above is also Borel as desired.
\end{proof}

\section{Banach spaces having all properties in $\mathcal C_c$}

We have shown that $\mathrm{CC}_E$ is complete  analytic as long as $E$ is a separable Banach space which does not satisfy all properties in    $\mathcal{C}_c$ (see Corollary \ref{CorCCE.notSchur.NotAP}). In this section, we take care of the (few) remaining spaces. We start by recalling that  $\mathcal C_c$ consists of isomorphically invariant properties holding for $0$ and $\mathbb R$ and closed under complemented subspaces and countable $\ell_1$-sums.

The following is the main trick required for proving that $\mathrm{CC}_E$ is complete analytic for Banach spaces $E$ satisfying all properties in $\mathcal C_c$.

\begin{lemma}\label{Lemma.Fin.Sum} 
Let $E$ be an infinite dimensional separable Banach space which has all properties in $\mathcal C_c$. Then, there are separable Banach spaces $(E_n)_{n}$ such that $E\overset{c}{\longhookrightarrow}(\bigoplus_n E_n)_1$, but $E$ is not isomorphic to any complemented subspace of  $E_1\oplus(\bigoplus_{j=1}^m E_{n_j})$ for any   $n_1,\ldots,n_m\geq 2$.
\end{lemma}
\begin{proof}
Let $\mathcal P_E$ be the class of spaces $Y$ such that  \[\forall Z\in \SB, \ E\overset{c}{\longhookrightarrow} Y\oplus Z\ \text{ implies }\ \exists F\in \SB_{<\infty} \ \text{ such that }\ E\overset{c}{\longhookrightarrow} F\oplus Z.\]
Letting $Z=\{0\}$,  we have that   $E$ does not have  $\mathcal P_E$. Therefore, since   $E$ has all properties in $\mathcal C_c$,  $\mathcal P_E$ is not in $\mathcal C_c$. As $\mathcal P_E$   is  an   isomorphic property holding for all finite-dimensional spaces and  passing   to complemented subspaces, this implies that $\mathcal P_E$ is not closed under $\ell_1$-sums. 

While   $\mathcal P_E$ is not closed under $\ell_1$-sums, it is in fact straightforward that  $\mathcal P_E$ is closed   under finite $\ell_1$-sums. Therefore, there must be a sequence $(Y_n)_{n=1}^\infty$ in $\mathcal P_E$ such that $(\bigoplus_n Y_n)_1$ is not in $\mathcal P_E$. We can then pick $Z\in \SB$ such that $ 
 E$ complementably embeds into $Z\oplus (\bigoplus_n  Y_n)_1$ but not into   $ Z\oplus F$ for any finite dimensional Banach space $F$. 
 
 Let  $E_1=Z$ and   $E_{n+1}=Y_n$ for all $n\in\N$. So, $E$ complementably embeds into  $(\bigoplus_n E_n)_1$ as required. Moreover, if there are $n_1,\ldots,n_m\geq 2$ such that $E$ complementably embeds into  $E_1\oplus(\bigoplus_{j=1}^m E_{n_j})$, then, using that $(\bigoplus_{j=1}^m E_{n_j})\in \mathcal P_E$, we have that $E$ complementably embeds into $E_1\oplus F$ for some finite dimensional $F$. This contradicts our choice of $E_1=Z$.
\end{proof}

We now recall the concept of $\ell_2$-tree sum of $\ell_1$-sums of Banach spaces (see \cite{Dodos2010LectureNotes}). Let $\bar E=(E_{\bar n})_{\bar n\in \N^{<\infty}}$ be a family of Banach spaces and $c_{00}(\N^{<\infty},\bar E)$
be the vector space of all finitely supported families $(x_{\bar n})_{\bar n\in \N^{<\infty}}$ such that each $x_{\bar n}\in E_{\bar n}$. Endow $c_{00}(\N^{<\infty},\bar E)$ with the norm given by 
\begin{align*}&\left\|(x_{\bar n})_{\bar n\in \N^{<\infty}}\right\|\\
&=\sup\left\{\left(\sum_{i=1}^k\left(\sum_{\bar n\in I_i}\|x_{\bar n}\|_{E_{\bar n}}\right)^{2}\right)^{1/2}\mid (I_i)_{i=1}^k\text{ incomparable segments of }\N^{<\infty}\right\}\end{align*}
for all $(x_{\bar n})_{\bar n\in \N^{<\infty}}$ in $c_{00}(\N^{<\infty},\bar E)$. Denote the  completion of $c_{00}(\N^{<\infty},\bar E)$ with this norm by $R_{\bar E}(\N^{<\infty})$. For each $T\subseteq \N^{<\infty}$,  let $R_{\bar E}(T)$ denote the closure of all  $(x_{\bar n})_{\bar n\in \N^{<\infty}}$ such that $x_{\bar n}=0$ if $\bar n\not\in T$. If $T\in \Tr$, the spaces $R_{\bar E}(T)$ are called the \emph{$\ell_2$-tree sums of the $\ell_1$-sums of $\bar E$}. 
For each  $F\subseteq T$, we let   $P_{F}\colon R_{\bar E}(T)\to R_{\bar E}(F)$   denote the canonical projection which erases all coordinates which are not in $F$.  Clearly, $\|P_F\|\leq 1$.

 The following lemma can be viewed as a vector-valued consequence of the shrinking property of the canonical basis of Baire sums over well-founded trees (cf.\ \cite[Theorem 1.2]{Bossard2002Fund}). We include a direct proof for completeness.

\begin{lemma}\label{lemma.applix.eps.RTE.Proj}
Let $\bar E=(E_{\bar n})_{\bar n\in \N^{<\infty}}$ be a family of Banach spaces and $(R_{\bar E}(T))_{T\in \Tr}$ be defined as above. Let   $T\in\WF$,  $S$ be a Banach space with the Schur property, and   $A\colon R_{\bar E}(T)\to S$ be a bounded operator. Then, for all   $\varepsilon>0$, there is a finite $F\subseteq T$ such that $\|A(\mathrm{Id}-P_F)\|\leq  \varepsilon$, where $ \mathrm{Id}$ denotes the identity on $R_{\bar E}(T)$.
\end{lemma}

\begin{proof}
The proof proceeds by transfinite induction on the order of   trees. The empty tree and a single node are immediate. Fix a countable ordinal  $\alpha$ and suppose that the conclusion of the lemma holds for all families $\bar E=(E_{\bar n})_{\bar n\in \N^{<\infty}}$  of Banach spaces and all trees with order smaller than $\alpha$. Let $T\in \Tr$ have order $\alpha$ and from now on fix a family of Banach spaces $\bar E=(E_{\bar n})_{\bar n\in \N^{<\infty}}$. Let us show the lemma also holds for these objects.  For that, fix $\eps>0$.

For each $m\in\N$, let $T_m$ be as in \eqref{Eq.Tbarm.} and let $\bar E(m)=(E_{(m)^{\smallfrown}\bar n})_{\bar n\in \N^{<\infty}}$. So, 
\begin{equation}\label{Eq.RTE.dec}
R_{\bar E}(T)\cong E_{\emptyset}\oplus \left(\bigoplus_m R_{\bar E(m)}(T_m)\right)_{\ell_2}.\end{equation}
In order to simplify notation, from now on, we identify these spaces. 

For each $m_0\in\N$, let  $Q_{m_0}$ denote the projection of $(\bigoplus_m R_{\bar E(m)}(T_m))_{\ell_2}$ onto $\left(\bigoplus_{m=1}^{m_0} R_{\bar E(m)}(T_m)\right)_{\ell_2}$. 
As $S$ has the Schur property, it is immediate that there is $m_0\in\N$ such that 
\[\|A(\mathrm{Id}-(P_{\{\emptyset\}}+Q_{m_0}))\|\leq \frac{\eps}{2},\]
where $\mathrm{Id}$ denotes the identity on $R_{\bar E}(T)$.
As $o(T_m)<\alpha$ for all $m\in\N$, the inductive hypothesis gives that the conclusion of the lemma holds for all $T_m$ and $\bar E(m)$, $m\in\N$. Therefore, for each $m\in \{1,\ldots, m_0\}$, there is a finite $F(m)\subseteq T_m$ such that 
\[\|A(\mathrm{Id}-P_{F(m)})_{\restriction {R_{\bar E(m)}(T_m)}}\|\leq \frac{\eps}{2m_0}.\]
Letting \[F=\{\emptyset\}\cup\bigcup_{m=1}^{m_0}\{(m)^{\smallfrown}\bar n\mid \bar n\in F(m)\}\] we have that 
\begin{align*}\|A(\mathrm{Id}-P_{F})\|&\leq \|A(\mathrm{Id}-(P_{\{\emptyset\}}+Q_{m_0}))\|+\|A(P_{\{\emptyset\}}+Q_{m_0}-P_{F})\|\\
&\leq\frac{\eps}{2}+ \sum_{m=1}^{m_0}\|A(\mathrm{Id}-P_{F(m)})_{\restriction {R_{\bar E(m)}(T_m)}}\|\\
\\
&\leq \eps,
\end{align*}
and we are done.
\end{proof}

 The following lemma is standard and its proof follows similarly to the construction in the proof of Theorem \ref{Theorem.Map.Phi}, so we omit it. 

\begin{lemma}\emph{(cf.}\ \cite[Lemma 2.4]{Bossard2002Fund}\emph{)}.
Given a family $\bar E=(E_{\bar n})_{\bar n\in \N^{<\infty}}$ of separable Banach spaces, there is a Borel map $\varphi_{\bar E}\colon \Tr\to \SB$ such that $\varphi_{\bar E}(T)\cong R_{\bar E}(T)$ for all $T\in \Tr$.\qed\label{Lemma.Borel.Map.RET}
\end{lemma}

\begin{proof}[Proof of Theorem \ref{Thm.main.general.result.all.E}]
Let $E$ be an infinite dimensional separable Banach space. By Corollary \ref{CorCCE.notSchur.NotAP}, $\mathrm{CC}_E$ is complete analytic as long as there is a property in $\mathcal C_c$ which $E$ does not satisfy. We are then left to show the same holds if $E$ also satisfies all properties in $\mathcal C_c$. Suppose this is the case for $E$. By Lemma~\ref{Lemma.Fin.Sum}, we can pick a sequence   $(E_n)$ in $\SB$ such that $E\overset{c}{\longhookrightarrow}(\bigoplus_n E_n)_{\ell_1}$, but $E$ is not isomorphic to any complemented subspace of $E_1\oplus(\bigoplus_j E_{n_j})$ for any $n_1,\ldots, n_m\geq 2$. For each $\bar n\in \N^{<\infty}$, let $E_{\bar n}=E_{|\bar n|+1}$ and set $\bar E=(E_{\bar n})_{\bar n\in \N^{<\infty}}$. 

If $T\in \IF$, then $(\bigoplus_nE_n)_{\ell_1}$ is complemented in $R_{\bar E}(T)$ and, in particular, so is $E$. Let $T\in \WF$ and let us show that $E$ is not isomorphic to a complemented subspace of $R_{\bar E}(T)$. Suppose otherwise and fix bounded operators \[
 E\xrightarrow{J} R_{\bar E}(T)\xrightarrow{A} E\ \text{ with }\  AJ=I_E.
\]
Since $E$ has all properties in $\mathcal C_c$, it has the Schur property and  Lemma~\ref{lemma.applix.eps.RTE.Proj} gives a finite $F\subseteq T$ with
\[
 \|\mathrm{Id}_E-AP_FJ\|\leq\|A(\mathrm{Id}_{R_{\bar E}(T)}-P_F)\|\|J\|<1,
\]
where $\mathrm{Id}_E$ and $\mathrm{Id}_{R_{\bar E}(T)}$ denote the identities on $E$ and $R_{\bar E}(T)$, respectively.
By basic Banach algebra theory, this implies that the operator  $U=AP_FJ$ is invertible. This allows us to write  \[\mathrm{Id}_E=(U^{-1}A|_{P_F[R_{\bar E}(T)]})P_FJ\] and $E$ is isomorphic to a complemented subspace of the image of $P_F$. This image is isomorphic to a finite sum of the spaces in $(E_n)_n$ in which $E_1$ only appears at most once. By our choice of $(E_n)_n$, this is not possible. This gives us a contradiction and therefore $E$ is not isomorphic to a complemented subspace of $R_{\bar E}(T)$.

Use then Lemma \ref{Lemma.Borel.Map.RET} in order to pick a Borel map $\varphi_{\bar E}\colon \Tr\to \SB$ such that $\varphi_{\bar E}(T)\cong R_{\bar E}(T)$ for all $T\in \Tr$. By the above, we have that $\varphi_{\bar E}^{-1}(\mathrm{CC}_E)=\IF$. Together with Proposition \ref{Prop.Containing.Complemented.is.Analytic}, this finishes the proof.
\end{proof}

\begin{acknowledgments}
    We would like to thank R.\ Smith for useful comments on an earlier version of this draft. 
\end{acknowledgments}

\begin{leanformalization}
Lean formulations of the main theorem and its corollaries,
together with their supporting proofs, were produced using
GPT-6.2 Sol and checked in Lean 4 (version 4.33.1), using
Mathlib and additional source files included in the repository.
The source files and verification instructions are available at
\begin{center}
\url{https://github.com/demendoncabraga/complexity_AP}
\end{center}
\noindent
The only external mathematical result supplied as an explicit
hypothesis is Enflo's \cite[Theorem 1]{Enflo1973Acta}, which is used for Corollaries \ref{Corollary.CCE.anyE.CA} and \ref{Cor.Smith}.
\end{leanformalization}

 \begin{AIusage}
This work started in June of 2024, and the construction of the Borel map   $T\mapsto X_{T,P}$ was done back then with no usage of any generative artificial intelligence. However, we had not been able to finish the argument and, more precisely, we did not have a proof for  \eqref{Claim.left.behind}. The proof for this claim was obtained with the help of GPT-6 Astra, which allowed us to obtain Theorem~\ref{Theorem.Map.Phi} and, consequently, Corollary~\ref{CorCCE.notSchur.NotAP}. The remaining of the proof of Theorem~\ref{Thm.main.general.result.all.E} was found by  GPT-6 Astra. The reference \cite{FigielJohnsonPelczynski2011Israel} in Remark \ref{Remark} was also obtained with GPT-6 Astra. Moreover, as detailed above, GPT-6.2 Sol was used to formalize the results in this paper in Lean.
\end{AIusage}


\end{document}